\documentclass[11pt]{amsart}
\usepackage{amsmath,amssymb,amsthm}
\usepackage[margin=1.1in]{geometry}
\usepackage{hyperref}

\newtheorem{theorem}{Theorem}
\newtheorem{hypothesis}[theorem]{Hypothesis}
\newtheorem{proposition}[theorem]{Proposition}
\newtheorem{corollary}[theorem]{Corollary}
\newtheorem{lemma}[theorem]{Lemma}
\newtheorem{question}[theorem]{Question}
\theoremstyle{remark}
\newtheorem{remark}[theorem]{Remark}

\newcommand{\R}{\mathbb{R}}
\newcommand{\xistd}{\xi_{\mathrm{std}}}

\title[Conditional consequences of the proposed exotic four-spheres]{Conditional consequences of the proposed exotic four-spheres for four-manifolds and solenoids}
\author{Alberto Verjovsky}

\date{December 6, 2026}

\begin{document}
\raggedbottom

\begin{abstract}
This expository paper asks what would follow if Theorem~1.1 of the
December 4, 2026 OpenAI preprint \emph{Exotic four-spheres detected by
Khovanov homology} is correct. As of December 6, 2026, I am unaware of a published
independent verification of that theorem. Every claim made here about the resulting exotic manifolds and solenoids
is conditional on the correctness of that theorem. Removing a coordinate ball from
one of the proposed spheres leaves a topological four-ball $C$ which,
under this hypothesis, cannot embed smoothly in standard $S^4$.
Inserting $C$ in a four-torus changes its smooth structure, as does the
corresponding operation in every connected finite cover. These exotic tori
admit no complex structure. Their common universal
cover is a large exotic $\R^4$ with no standard end. Towers of finite covers
give two inequivalent smooth structures on the same four-dimensional
McCord solenoid, distinguished by the smooth universal covers of their leaves.
We also discuss contact
boundaries, $h$-cobordisms, Gluck surgery and the exteriors of
Cappell--Shaneson knots.
\end{abstract}

\maketitle

\section{Introduction}

This is an expository paper about the consequences of Theorem~1.1 of
\cite{P}. I have been interested in exotic spheres since learning of
Milnor's seven-spheres \cite{Mi} and the work of Kervaire and Milnor
\cite{KM}. In dimension four one can ask what becomes of an exotic
sphere when one removes a small open ball. The result has boundary
$S^3$ and is homeomorphic to $D^4$. Can it sit smoothly inside the
ordinary four-sphere? The preprint \cite{P} proposes a family for which
the answer is no. I assume their theorem throughout; I do not give an
independent proof of it.
The scope of the accompanying Lean formalization is described in
\cite{LeanScope}: it concerns the existence of an exotic sphere by a
monopole argument. The assertion needed below is specific to the spheres
of \cite{P} and includes persistence under connected sum and the
non-embedding of their punctures.

Consider the four-torus. Replace a ball
in $T^4$ by the punctured sphere. A homeomorphism can absorb the
replacement. A diffeomorphism would lift the inserted ball to the ordinary
universal cover $\R^4$, where it cannot embed. The same argument detects
the change of smooth structure in every finite cover. In the universal
cover of the modified torus one sees the replacement repeated at every
point of $\mathbb Z^4$.
\subsection*{The preprint \cite{P}}
Building on the skein lasagna modules of Morrison, Walker and Wedrich
\cite{MWW}, and answering a question of Manolescu \cite{Ma} on whether these
modules detect exotic structures on closed four-manifolds, \cite{P} constructs
a sequence of closed smooth four-manifolds $X_i=X(K(p_{i1}),K(p_{i2}))$, the
\emph{knot-bar spheres}. The construction starts with a four-holed sphere bundle
over a pair of pants, fills a corner, and attaches four ``bars,'' two of which are built from knot
exteriors of satellite knots with $(2,p)$ torus-knot companions. Four copies
of $T^2\times D^2$ cap the remaining boundary. The main
theorem \cite[Theorem~1.1]{P} asserts:
\begin{enumerate}
\item[(1)] each $X_i$ contains a normally framed oriented torus such that the
surfaces consisting of $j$ pairs of parallel copies, one of each orientation
in each pair, represent linearly independent classes as $j\geq 0$ varies in
the rational $\mathfrak{gl}_2$ skein lasagna module of $X_i$;
\item[(2)] for every smooth homotopy four-sphere $S$, the manifold $X_i\#S$ is
  homeomorphic but not diffeomorphic to $S^4$, and every handle decomposition
  of $X_i\#S$ has both a one-handle and a three-handle;
\item[(3)] removing an open coordinate ball from $X_i\#S$ gives an exotic
  compact four-ball that admits no smooth embedding in $S^4$.
\end{enumerate}
On standard $S^4$ a closed surface misses a point and lies in a ball, where
its class evaluates to a scalar multiple of the empty surface. The independent
classes of (1) thus distinguish $X_i$ from $S^4$. Part (2) uses a separate
argument for the connected sums. In particular, \cite{P} gives negative
answers to both handle questions in Kirby's 1997 list
\cite[Problem~4.18]{KirbyList}. The proof uses the gluing theorem of
\cite{OF}. The papers \cite{OM,OK} concern connected sums and knotted
two-spheres. A separate gauge-theoretic construction is announced in
\cite{OD,OE}.

Two properties of these spheres enter the proofs below. Their exotic
smooth structure alone suffices for the compact disk and cobordism
constructions. The results about covers and circle fibrations use the
stronger assertion that the punctured sphere cannot embed in $S^4$.
In particular the large exotic $\R^4$ obtained by deleting a point
has a different end from the universal cover of the modified torus.

\subsection*{Standing hypothesis for all the examples}
Throughout, $M$ denotes one of the homotopy four-spheres $X_i\#S$ of
\cite{P}, where $S$ is any oriented smooth homotopy four-sphere. We use the
following statements from \cite[Theorem~1.1(2),(3)]{P}.
Coordinate balls are smoothly embedded closed balls. We write $\cong$ for
a diffeomorphism of manifolds and $\approx$ for a homeomorphism.

\begin{hypothesis}[{\cite[Theorem~1.1(2),(3)]{P}}]\label{thm:input}
\leavevmode
\begin{enumerate}
\item $M$ is homeomorphic but not diffeomorphic to $S^4$. Every handle
  decomposition of $M$ contains both a one-handle and a three-handle.
\item If $B\subset M$ is a coordinate ball, then $C = M\setminus \operatorname{int} B$
  is homeomorphic to $D^4$ and admits no smooth embedding in standard $S^4$.
\end{enumerate}
\end{hypothesis}

Every proposition, corollary and application concerning $M$, its puncture,
the modified tori or their solenoids is to be read under
Hypothesis~\ref{thm:input}.

By Palais's disk theorem \cite{Pa}, any two smoothly embedded closed four-balls in a
connected four-manifold are ambient isotopic, possibly after composing with an
orientation reversal of the ball. So the diffeomorphism type of $C$ does not
depend on the choice of $B$.

\section{The punctured sphere is an exotic $\R^4$}

\begin{proposition}\label{prop:R4}
For every $p\in M$, the manifold $M\setminus\{p\}$ is homeomorphic but not
diffeomorphic to $\R^4$. It is a \emph{large} exotic $\R^4$, and it is
\emph{standard at infinity}: it has an end neighbourhood diffeomorphic to
$S^3\times[0,\infty)$.
\end{proposition}

\begin{proof}
By Hypothesis~\ref{thm:input}(1), $M\setminus\{p\}\approx S^4\setminus\{\mathrm{pt}\}\approx\R^4$.
Let $B$ be a coordinate ball centred at $p$ and put $C=M\setminus\operatorname{int}B$.
Suppose $\varphi\colon M\setminus\{p\}\to\R^4$ were a diffeomorphism. Then
\[
C \subset M\setminus\{p\} \xrightarrow{\ \varphi\ } \R^4 \subset S^4
\]
would be a smooth embedding of $C$ in $S^4$, contradicting
Hypothesis~\ref{thm:input}(2). In fact no smooth embedding of
$M\setminus\{p\}$ in standard $\R^4$ is possible, since its restriction
would embed $C$. This is the meaning of \emph{large} here. Finally,
$B\setminus\{p\}\cong S^3\times[0,\infty)$ is a closed neighbourhood of the end.
\end{proof}

\begin{remark}
Conversely, a smooth manifold homeomorphic to $\R^4$ with a specified
standard end can be capped at infinity using that end chart. Its one-point
compactification is a smooth homotopy four-sphere. If the open manifold
is exotic, so is this compactification. For an arbitrary homotopy
four-sphere $Y$, however, the puncture is standard precisely when $[Y]$
is invertible in the oriented connected-sum monoid
\cite[\S2]{GEnds}: deleting a point gives the interior of
$Y\setminus\operatorname{int}D^4$, by stretching a collar.
Hypothesis~\ref{thm:input} excludes invertibility for the spheres considered here.
\end{remark}

\section{Cutting the end gives an exotic disk}

Use the radial chart on $B\setminus\{p\}$, with $t=-\log(r/r_0)$, where $r_0$
is the radius of $B$. Thus $0\leq t<\infty$ and $p$ is at $+\infty$.
For $t>0$ set
\[
C_t \;=\; M\setminus\bigl(S^3\times(t,\infty)\cup\{p\}\bigr).
\]

\begin{proposition}\label{prop:disk}
For every $t>0$, $C_t$ is diffeomorphic to $C$. It is homeomorphic but not
diffeomorphic to $D^4$.
\end{proposition}

\begin{proof}
The set $S^3\times(t,\infty)\cup\{p\}$ is a smaller open round ball in the
chart, so $C_t\cong C$ by the disk theorem. The boundary $S^3\times\{t\}$ is
locally flat in $M\approx S^4$, so the topological Schoenflies theorem makes
$C_t$ a topological four-ball.

We give two proofs that $C_t$ is not standard.

\emph{First proof.} Standard $D^4$ embeds smoothly in $S^4$, but $C_t$ does
not, by Hypothesis~\ref{thm:input}(2).

\emph{Second proof, using only that $M$ is exotic.} We have
$M = C_t\cup_{S^3} D^4$. If $C_t\cong D^4$, then $M$ would be a twisted double
$D^4\cup_f D^4$ with $f\in\operatorname{Diff}(S^3)$. By Cerf's theorem \cite{Ce}
($\Gamma_4=0$), $f$ is isotopic to an element of $O(4)$, so $M\cong S^4$. This
is a contradiction.
\end{proof}

\begin{remark}
The second proof applies to the compact disk obtained from every exotic
homotopy four-sphere. The non-embedding assertion for $C$ also gives the
conclusion about the open puncture in Proposition~\ref{prop:R4}.
\end{remark}

\begin{remark}
The argument uses the product slices $S^3\times\{t\}$ of the collar coming from
the ball around $p$. For a sphere in this collar separating $p$ from
$\partial B$, identifying its $p$-side as a smooth ball would require a
smooth Schoenflies assertion.
\end{remark}

\begin{corollary}\label{cor:handles}
Every handle decomposition of $C$ contains a one-handle and a three-handle.
\end{corollary}

\begin{proof}
Adding a single four-handle to a decomposition of $C$ gives a decomposition of
$M$ with the same handles of index $1$ and $3$. Apply
Hypothesis~\ref{thm:input}(1).
\end{proof}

\section{Contact structures on the boundary}

We orient $\partial C$ by the outward-normal convention and use positive
cooriented contact structures. The standard contact structure $\xistd$ is the field of
complex tangencies on the unit sphere in $\mathbb C^2$. By Eliashberg's
classification it is the unique tight contact structure on $S^3$ up to
isotopy. All other isotopy classes are overtwisted.

For a weak filling $(C,\omega)$, the boundary orientation is the contact
orientation and $\omega$ is positive on the contact planes. A strong
filling has, in addition, an outward Liouville vector field $V$ near
the boundary: $\mathcal L_V\omega=\omega$ and $\iota_V\omega$ restricts
to a defining contact form. For a concave boundary the vector field points
inward.

\begin{proposition}\label{prop:contact}
There is no contact structure $\xi$ on $\partial C\cong S^3$ such that $C$ is a
weak or strong symplectic filling of $(S^3,\xi)$. In particular, $C$ admits no
Stein domain structure.
\end{proposition}

\begin{proof}
If $\xi$ is overtwisted, then $(S^3,\xi)$ has no weak filling, by Eliashberg
and Gromov \cite{El,Gr}. If $\xi=\xistd$, then every minimal weak or strong symplectic
filling of $(S^3,\xistd)$ is diffeomorphic to $D^4$, by Gromov, Eliashberg and
McDuff \cite{McD}; see \cite[Corollary~3.3]{GZ}. Since $H_2(C)=0$, the area of a
closed symplectic surface in $C$ would vanish. Thus $C$ is minimal,
so it would have to be diffeomorphic to $D^4$. This contradicts
Proposition~\ref{prop:disk}.

The statement about Stein structures also follows from
Corollary~\ref{cor:handles}. A Stein domain of complex dimension two has a
handle decomposition with handles of index at most $2$.
\end{proof}

\begin{proposition}[The formal obstruction vanishes]\label{prop:formal}
$C$ carries an almost complex structure whose induced plane field on
$\partial C$ is homotopic to $\xistd$.
\end{proposition}

\begin{proof}
The oriented tangent bundle of the contractible manifold $C$ is trivial.
Choose a positive almost complex structure $J$ using an oriented frame.
Its boundary plane field is $T\partial C\cap J(T\partial C)$, with its
complex orientation. Here $c_1^2=0$, $\sigma=0$ and $\chi=1$. With the
convention $4d_3=\theta$ for Gompf's invariant \cite{GStein},
\[
d_3 \;=\; \tfrac14\bigl(c_1^2-3\sigma-2\chi\bigr) \;=\; -\tfrac12 \;=\; d_3(\xistd).
\]
On $S^3$, homotopy classes of plane fields are determined by $d_3$, since
$H^2(S^3;\mathbb{Z})=0$.
\end{proof}

\begin{remark}[Concave boundary]
No symplectic form on $C$ can have concave contact-type boundary.
Indeed, $H^2(C;\R)=0$, so write $\omega=d\lambda$. If $V$ is an inward
Liouville vector field along the boundary, put
$\alpha=(\iota_V\omega)|_{\partial C}$. The restriction of $\lambda$
differs from $\alpha$ by a closed one-form, which is exact on $S^3$.
With the boundary orientation, Stokes' theorem gives
\[
 0<\int_C\omega^2=\int_{\partial C}\lambda\wedge d\alpha
   =\int_{\partial C}\alpha\wedge d\alpha<0 .
\]
The last sign follows from
$\iota_V(\omega^2)=2(\iota_V\omega)\wedge\omega$ and the inward direction of $V$.
\end{remark}

\begin{remark}[The interior]
The open manifold $\operatorname{int} C$ is almost complex, so it carries
symplectic forms by Gromov's $h$-principle for open manifolds. None of them
extends to $C$ with convex contact-type boundary.
\end{remark}

\section{Further corollaries: $h$-cobordisms, dimension five, corks}

Recall that a compact cobordism is an $h$-cobordism if each boundary inclusion
is a homotopy equivalence. The corollaries in this section use only that $M$ is an exotic homotopy
four-sphere.

\begin{corollary}[A non-product five-dimensional $h$-cobordism]\label{cor:h5}
There is a smooth $h$-cobordism $W^5$ from $M$ to $S^4$ that is homeomorphic
but not diffeomorphic to $S^4\times[0,1]$.
\end{corollary}

\begin{proof}
By Kervaire's bounding theorem \cite{Kerv}, $M$ bounds a smooth
contractible five-manifold. Removing an interior coordinate ball gives
$W$. Van Kampen shows that $W$ is simply connected. Excision for the
removed ball gives the homology of $S^4$ in $W$, generated in degree
four by the new boundary sphere. The relative fundamental class gives
the same generator, up to sign, on $M$. Both boundary inclusions are
therefore homotopy equivalences by the homological Whitehead theorem.
If $W$ were a product, $M$ would be diffeomorphic to $S^4$. Since $W$ is simply
connected, Freedman's five-dimensional topological $h$-cobordism theorem \cite{F} shows
that $W$ is a topological product.
\end{proof}

\begin{remark}
Kervaire's theorem puts every oriented homotopy four-sphere in the same
smooth $h$-cobordism class. The oriented diffeomorphism classes form a
monoid under connected sum. In this monoid the class of $M$ has no inverse,
by \cite[Theorem~1.1(2)]{P}.
\end{remark}

\begin{corollary}[A non-product four-dimensional $h$-cobordism between $3$-spheres]\label{cor:h4}
Let $B'\subset\operatorname{int}C$ be a small coordinate ball and put
$H=C\setminus\operatorname{int}B'$. Then $H$ is a smooth $h$-cobordism from
$S^3$ to $S^3$ that is homeomorphic but not diffeomorphic to $S^3\times[0,1]$.
\end{corollary}

\begin{proof}
Van Kampen applied to $C=H\cup B'$ gives $\pi_1H=0$. By excision
$H_*(C,H)\simeq H_*(D^4,S^3)$; the connecting map gives a generator of
$H_3(H)$ represented by $\partial B'$, and the other positive-degree
homology vanishes. The relative fundamental class of $H$ identifies the
two boundary classes up to sign. The homological Whitehead theorem now
applies to each boundary inclusion. If
$H\cong S^3\times[0,1]$, then $C = H\cup B'$ would be diffeomorphic to a collar
on $D^4$, hence to $D^4$. This contradicts Proposition~\ref{prop:disk}.
Topologically, $C$ is a ball and $B'$ is a locally flat sub-ball, so $H$ is a
topological product by the annulus theorem in dimension four \cite{Q}.
\end{proof}

\begin{remark}
Conversely, cap both ends of any smooth $h$-cobordism between three-spheres
by four-balls. Van Kampen and Mayer--Vietoris give a homotopy four-sphere.
If this sphere is standard, its two disjoint cap balls can be shrunk and
moved by ambient isotopy to small round balls. Their complement is a product.
This proves the equivalence with smooth four-dimensional Poincar\'e.
\end{remark}

\begin{corollary}[An exotic five-disk]\label{cor:D5}
The contractible manifold $\Delta^5 = W\cup_{S^4}D^5$ has boundary $M$. It is
homeomorphic but not diffeomorphic to $D^5$. Its interior is diffeomorphic to
standard $\R^5$.
\end{corollary}

\begin{proof}
By Corollary~\ref{cor:h5}, $W$ is a topological product, so $\Delta^5$ is a
topological five-ball. A diffeomorphism $\Delta^5\cong D^5$ would restrict to
$M\cong S^4$. The interior is a contractible open five-manifold that is simply
connected at infinity, so it is standard $\R^5$ (Stallings \cite{St}; smooth structures
on $\R^5$ are unique).
\end{proof}

\begin{corollary}[Products with a circle and a line]\label{cor:stab}
$M\times S^1\cong S^4\times S^1$ and $M\times\R\cong S^4\times\R\cong\R^5\setminus\{0\}$.
In particular, $M$ embeds smoothly in $\R^5$.
\end{corollary}

\begin{proof}
$W\times S^1$ is a six-dimensional $h$-cobordism from $M\times S^1$ to
$S^4\times S^1$. Its Whitehead torsion lies in $\operatorname{Wh}(\mathbb{Z})=0$,
so it is a product by the $s$-cobordism theorem. Passing to infinite cyclic
covers gives $M\times\R\cong S^4\times\R$. Then
$M = M\times\{0\}\subset M\times\R\cong\R^5\setminus\{0\}\subset\R^5$.
\end{proof}

\begin{corollary}[Stabilization]
For some $k\ge 1$, $M\#k(S^2\times S^2)$ is diffeomorphic to $\#k(S^2\times S^2)$.
\end{corollary}

\begin{proof}
This is Wall's stabilization theorem \cite{W} for the $h$-cobordant simply connected manifolds $M$
and $S^4$.
\end{proof}

\begin{corollary}[A cork in $S^4$ whose twist changes the smooth structure]
There is a contractible submanifold $A_0\subset S^4$ and an involution
$\tau$ of $\partial A_0$ such that cutting out $A_0$ and regluing it by $\tau$
produces $M$.
\end{corollary}

\begin{proof}
Apply the cork theorem \cite{CFHS,KiC,Matv} to the smooth $h$-cobordism
of Corollary~\ref{cor:h5}. The boundary involution extends
homeomorphically across the cork.
\end{proof}

\section{Connected sums, four-tori and their covers}

Take a coordinate ball $D$ in a connected smooth four-manifold $X$ and
a coordinate ball $B$ in $M$. The connected sum is obtained by gluing
$C=M\setminus\operatorname{int}B$ to $X\setminus\operatorname{int}D$
along their boundary spheres. Use oriented charts and an
orientation-reversing identification in the oriented case. In the
nonorientable case choose a local orientation at the gluing ball. The
choice of a reflection in the sphere coordinates makes the usual gluing
explicit; Cerf's theorem allows any boundary diffeomorphism of the
same degree. In the topological category a homeomorphism $C\to D^4$
can realize the prescribed boundary identification: correct a chosen
homeomorphism by the radial extension of a self-homeomorphism of $S^3$.
Thus one gets a homeomorphism $X\#M\to X$ equal to the identity off the
replacement. In particular it identifies fundamental groups and their
covering subgroups.

\begin{corollary}\label{cor:covers}
Let $X$ be a connected closed smooth four-manifold, and suppose some covering space
$\widehat X\to X$ admits a smooth embedding in $S^4$. Then $X\#M$ is
homeomorphic but not diffeomorphic to $X$.
\end{corollary}

\begin{proof}
Since $M$ is homeomorphic to $S^4$, $X\#M$ is homeomorphic to $X\#S^4=X$. By
construction, $X\#M = (X\setminus\operatorname{int}D)\cup C$, so the exotic ball
$C$ sits in $X\#M$ as a compact submanifold. Suppose
$\varphi\colon X\#M\to X$ were a diffeomorphism. Pulling back the covering
$\widehat X\to X$ along $\varphi$ gives a covering of $X\#M$ whose total space
is diffeomorphic to $\widehat X$. The embedding of the simply connected
manifold $C$ lifts after a choice of base point. The lift is a smooth
immersion because the covering is a local diffeomorphism. It is injective
because its projection is injective, and compactness makes it an embedding.
Composition with $\widehat X\hookrightarrow S^4$ contradicts
Hypothesis~\ref{thm:input}(2).
\end{proof}

\begin{corollary}[Examples]\label{cor:examples}
Corollary~\ref{cor:covers} applies to the following manifolds $X$, so in each
case $X\#M$ is an exotic copy of $X$.
\begin{enumerate}
\item $X=T^4$, and more generally closed flat four-manifolds and
  nilmanifolds. The universal cover is $\R^4$.
\item $X=\Sigma_g\times\Sigma_h$ with $g,h\ge1$. The universal cover is
  $\R^2\times\R^2=\R^4$.
\item Closed hyperbolic four-manifolds. By the Cartan--Hadamard theorem, the
  universal cover is diffeomorphic to $\R^4$.
\item $X=S^1\times S^3$. The universal cover $\R\times S^3\cong\R^4\setminus\{0\}$
  embeds in $S^4$.
\item $X=\R P^4$. The universal cover is $S^4$.
\end{enumerate}
In particular, $T^4\#M$ is an exotic four-torus.
\end{corollary}

\subsection*{Finite covers of the four-torus}
Write $Y=T^4\#M$ and identify $\pi_1Y$ with $\mathbb Z^4$ by the
homeomorphism just constructed. Take $T^4=\R^4/\mathbb Z^4$ and choose
the gluing ball about the image of the origin, of radius less than $1/2$.

\begin{proposition}
For every subgroup $L\subset\mathbb Z^4$ of finite index $d$, the
corresponding smooth cover $Y_L$ is diffeomorphic to
$(\R^4/L)\#(\#_{j=1}^{d}M)$. It is homeomorphic to $T^4$ and admits
no diffeomorphism to the ordinary four-torus.
\end{proposition}
\begin{proof}
In $\R^4/L$ the inverse image of the gluing ball consists of $d$
disjoint balls indexed by $\mathbb Z^4/L$. Remove their interiors and
insert one copy of $C$ at each boundary, with the lifted gluing maps.
The projection on the complement and the identity from each inserted
copy to $C\subset Y$ define a smooth $d$-sheeted cover. The
boundary-compatible homeomorphisms to the deleted balls identify it with
the cover belonging to $L$. Successive gluings give the stated connected
sum. Since $L$ is a full lattice, $\R^4/L$ is a standard smooth torus.
Any diffeomorphism of $Y_L$ to it would lift the embedded $C$ to
standard $\R^4$, contrary to Hypothesis~\ref{thm:input}(2).
\end{proof}

\begin{figure}[htbp]
\centering
\setlength{\unitlength}{1pt}
\begin{picture}(258,102)
\put(16,32){\framebox(42,42){}}
\put(37,53){\circle{16}}
\put(37,53){\makebox(0,0){\scriptsize $C$}}
\put(37,14){\makebox(0,0){\small $T^4\#M$}}
\put(143,53){\vector(-1,0){68}}
\put(109,66){\makebox(0,0){\small degree $4$}}
\put(161,12){\framebox(84,84){}}
\put(203,12){\line(0,1){84}}
\put(161,54){\line(1,0){84}}
\multiput(182,33)(42,0){2}{\circle{16}}
\multiput(182,75)(42,0){2}{\circle{16}}
\multiput(182,33)(42,0){2}{\makebox(0,0){\scriptsize $C$}}
\multiput(182,75)(42,0){2}{\makebox(0,0){\scriptsize $C$}}
\end{picture}
\caption{The first two lattice directions for
$L=2\mathbb Z\times2\mathbb Z\times\mathbb Z^2$. Opposite sides of
each fundamental rectangle are identified. Each circle marks the site
of a four-ball replacement. The last two periods have length one.}
\label{fig:cover}
\end{figure}
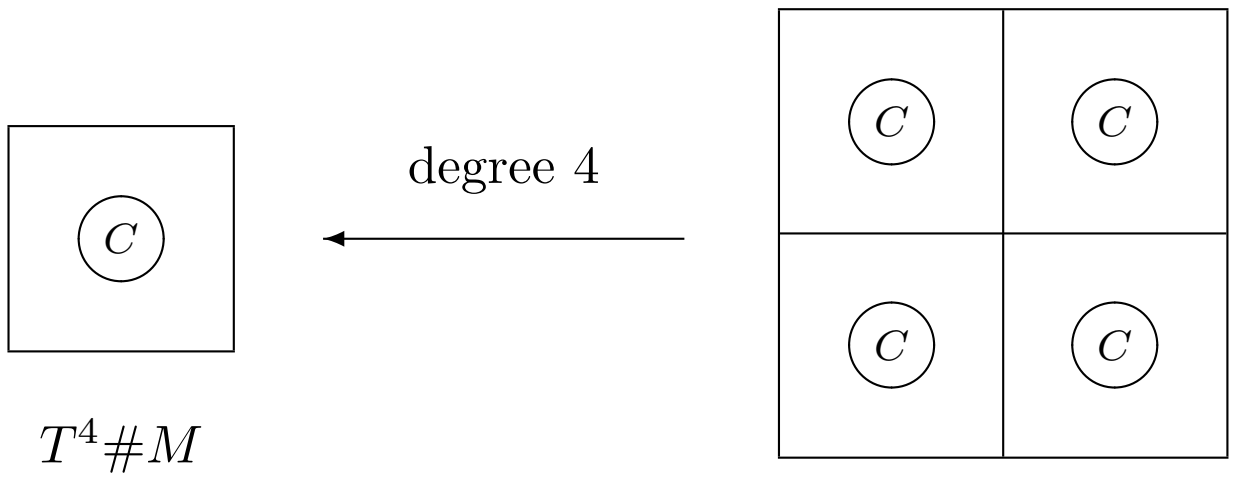

For example, doubling the first period replaces $\mathbb Z^4$ by
$2\mathbb Z\times\mathbb Z^3$. The two gluing balls are centered at the
classes of $0$ and $(1,0,0,0)$. The resulting cover is $T^4\#M\#M$,
and its deck involution exchanges the two inserted copies of $C$.
Doubling all four periods gives sixteen copies, one for each vertex
of $\{0,1\}^4$ modulo $2\mathbb Z^4$. Figure~\ref{fig:cover}
shows the intermediate case in which two periods are doubled.

The same description holds for any connected finite cover of an oriented
$X$: a degree-$d$ cover lifts one local replacement to $d$ replacements.
For nonorientable $X$, the local orientations of the lifted balls must
be retained. The example of $\R P^4$ below illustrates this point.

\begin{corollary}[A periodic exotic $\R^4$]\label{cor:periodic}
Let $R$ be the universal cover of $T^4\#M$. Concretely,
\[
R \;=\; \R^4\#_{\mathbb{Z}^4}M,
\]
the result of summing a copy of $M$ into $\R^4$ at every point of the lattice
$\mathbb{Z}^4$. Then:
\begin{enumerate}
\item $R$ is homeomorphic but not diffeomorphic to $\R^4$.
\item $R$ is a large exotic $\R^4$. It contains infinitely many pairwise
  disjoint copies of $C$, none of which embeds smoothly in standard $\R^4$.
\item The deck group $\mathbb{Z}^4$ acts on $R$ freely, properly and
  cocompactly by diffeomorphisms. Topologically, this action is conjugate to
  the standard action of $\mathbb{Z}^4$ on $\R^4$ by lattice translations.
\end{enumerate}
\end{corollary}

\begin{proof}
$T^4\#M$ is homeomorphic to $T^4$, so its universal cover is homeomorphic to
$\R^4$, by a homeomorphism that is equivariant for the deck actions. Each copy
of $C$ in $T^4\#M$ lifts to one copy over each lattice point. So $R$ contains
copies of $C$, and if $R$ were diffeomorphic to $\R^4$ then $C$ would embed in
$\R^4\subset S^4$, contradicting Hypothesis~\ref{thm:input}(2). The lifted balls form a locally finite family. Replacing each
by the same boundary-compatible topological ball gives a homeomorphism to
$\R^4$ intertwining deck transformations with lattice translations.
\end{proof}

\begin{corollary}\label{cor:end}
No neighbourhood of infinity in $R$ embeds smoothly in $S^4$. In
particular, $R$ is not standard at infinity and is not diffeomorphic to
$M\setminus\{p\}$.
\end{corollary}
\begin{proof}
Let $K\subset R$ be compact and choose a lifted copy $C_0$ of $C$.
Proper discontinuity implies that only finitely many translates of
$C_0$ meet $K$. Hence $R\setminus K$ contains an entire copy of $C$.
The product $S^3\times[0,\infty)$ embeds smoothly in $S^4$.
Proposition~\ref{prop:R4} now distinguishes the two open manifolds.
\end{proof}

\begin{corollary}
If $X$ is a closed four-manifold with a Riemannian metric of
nonpositive sectional curvature, neither $X\#M$ nor any of its connected
finite covers admits such a metric.
\end{corollary}
\begin{proof}
Each cover contains a lift of $C$. A nonpositively curved metric on the
compact cover would be complete, and the Cartan--Hadamard theorem would
identify its smooth universal cover with a tangent space $\R^4$.
Lifting $C$ once more gives a contradiction. In particular the modified
four-tori admit no flat metric, and modifying a closed real hyperbolic
four-manifold in this way precludes even nonpositive sectional curvature.
\end{proof}

\begin{remark}[The other universal covers]
The same construction applies to the other manifolds in
Corollary~\ref{cor:examples}.
\begin{itemize}
\item For closed hyperbolic $X$, or for $X=\Sigma_g\times\Sigma_h$, the
  universal cover of $X\#M$ is an exotic $\R^4$ with a free, proper, cocompact
  smooth action of $\pi_1X$.
\item For $X=S^1\times S^3$, the universal cover of $X\#M$ is an exotic
  $S^3\times\R$ with a free smooth $\mathbb{Z}$-action, and its quotient is an
  exotic $S^1\times S^3$.
\item For $X=\R P^4$, the universal cover of $X\#M$ is $M\#\overline{M}$. The
  deck involution reverses orientation and swaps the two summands. This cover
  contains $C$, so it is again an exotic $S^4$. The quotient is an exotic
  $\R P^4$ whose double cover is an exotic sphere of the type considered here.
\end{itemize}
\end{remark}

\subsection*{Complex structures on the modified torus}
The usual four-torus underlies a complex torus $\mathbb C^2/\Lambda$
and carries a flat K\"ahler metric. Replacing one ball changes this
conclusion even if we allow an arbitrary complex structure or pass to
a finite cover.

\begin{corollary}\label{cor:complex}
No exotic smooth four-torus admits an integrable complex structure.
In particular, under Hypothesis~\ref{thm:input}, $T^4\#M$ and each of its
connected finite covers admit no K\"ahler structure.
\end{corollary}
\begin{proof}
Suppose a compact complex surface $Z$ is homeomorphic to $T^4$.
Since $b_1(Z)=4$, the theorem of Buchdahl and Lamari
\cite{Buch,Lam} gives a K\"ahler metric on $Z$. By Hodge decomposition
$h^{1,0}(Z)=2$. Its Albanese torus $A$ is the dual space of holomorphic
one-forms modulo their integral period lattice. Integration from a
base point defines the holomorphic Albanese map $a:Z\to A$.

By construction $a^*:H^1(A;\mathbb Z)\to H^1(Z;\mathbb Z)$ is an
isomorphism: the period map identifies the free part of $H_1(Z;\mathbb Z)$
with the lattice of $A$. Both integral cohomology rings are exterior
algebras on degree one. Therefore $a^*$ is an isomorphism in all degrees.
In degree four this gives $|\deg a|=1$. Thus $a$ is onto, and holomorphic
orientation at regular points gives $\deg a=1$.

If a fiber contained an irreducible compact curve $D$, then
$a_*[D]=0$. But $a_*$ is injective on $H_2(Z;\mathbb R)$, while a
K\"ahler form has strictly positive integral over $D$. Thus every fiber
is finite. A finite holomorphic map of degree one onto a smooth complex
surface is biholomorphic: it is finite and bimeromorphic and the target
is normal. We have proved the surface case of the cohomological
characterization of complex tori recalled in \cite[Theorem~1.1]{DJL}.
A real linear change of basis identifies the underlying smooth manifold
of $A$ with $\mathbb R^4/\mathbb Z^4$. This proves the corollary.
\end{proof}

\subsection*{Could the universal cover be Stein?}
Write $p:R\to Y$ for the universal cover of $Y=T^4\#M$. Any
integrable complex structure $J$ on $R$ which is preserved by a
finite-index subgroup $L\subset\mathbb Z^4$ descends to $R/L$: two
inverse branches of the covering differ locally by an element of $L$,
so their complex coordinates are holomorphically compatible. But $R/L$
is an exotic four-torus and Corollary~\ref{cor:complex} rules this out.
In particular, for any integrable $J$ on $R$, its stabilizer among the
deck transformations has infinite index.

\begin{question}
Does $R=\widetilde{T^4\#M}$ admit a Stein structure for some $M=X_i\#S$?
\end{question}
Here the smooth structure on $R$ is fixed, and the deck transformations
are allowed to change the complex structure. A Stein surface admits a
proper strictly plurisubharmonic exhaustion. If a Stein structure on
$R$ made the boundary of one of its embedded balls $C$ strictly
pseudoconvex on the $C$-side, a K\"ahler form from a Stein exhaustion
would give a weak filling of its boundary contact structure: the form
is positive on the complex tangent line and strict pseudoconvexity gives
the boundary contact orientation. This contradicts
Proposition~\ref{prop:contact}. An exhaustion need not have any of these
boundary spheres as a level set.

Gompf constructed exotic $\mathbb R^4$'s which are themselves Stein
\cite{GStein}. Bennett constructed large exotic $\mathbb R^4$'s
admitting smooth embeddings into Stein surfaces \cite{Bennett}. A
smooth open subset of a Stein surface need not be a Stein domain.
Neither construction identifies its examples with the smooth covering
manifolds $R$ above. The descent and filling arguments leave the question
for these particular covers undecided.

\section{McCord solenoids over a four-torus}\label{sec:solenoids}

In \cite[\S3.2, Example~1]{Verjovsky} I compared smooth structures on a
solenoid by comparing its leaves. The examples there use products of a
homotopy sphere with a one-dimensional solenoid. Here the base is a
four-torus and the leaves have dimension four. A finite cover of
$T^4\#M$ contains as many copies of $C$ as there are sheets. What
happens when we pass to the inverse limit of the covers?

\subsection*{Two towers over the same topological torus}
Put $X_0=T^4$, $Y_0=T^4\#M$, and let $h:Y_0\to X_0$ be the
homeomorphism given by replacing $C$ by an ordinary ball. Use $h$ to
identify the two fundamental groups with $G=\mathbb Z^4$. Choose a chain
\[
 G=L_0\supsetneq L_1\supsetneq L_2\supsetneq\cdots
\]
of finite-index subgroups. Write $X_j=\R^4/L_j$, and let $Y_j$ be the
corresponding connected cover of $Y_0$, with its lifted smooth structure.
The two towers have smooth covering projections as bonding maps. Put
\[
 \mathcal S_X=\varprojlim X_j,\qquad
 \mathcal S_Y=\varprojlim Y_j,\qquad
 K_L=\varprojlim G/L_j,\qquad H=\bigcap_{j\ge0}L_j.
\]
The inverse limit consists of compatible sequences, with the subspace
topology of the product. All covers are regular because $G$ is abelian.
The finite groups $G/L_j$ grow in order, and $K_L$ is a metrizable
profinite group without isolated points. As a space it is a Cantor set.
The projection to level zero makes each inverse limit a McCord solenoid
\cite{McCord,Verjovsky}.

For a coordinate ball $U$ in the base, pick compatible lifts through a
point above its center. The inverse image of $U$ has charts $U\times K_L$:
at level $j$ its sheets are indexed by $G/L_j$. A set $U\times\{t\}$ in
such a chart is called a plaque. The smooth coordinates along the plaques
come from the base, and all their derivatives vary continuously in the
transverse coordinate, as in \cite[Definitions~2, 8 and 12]{Verjovsky}.
A diffeomorphism of these solenoids is a homeomorphism which, together
with its inverse, is smooth along plaques. In particular it restricts to
a diffeomorphism between corresponding leaves in their intrinsic
manifold topologies.

\begin{theorem}\label{thm:solenoid}
For every such chain, $\mathcal S_Y$ and $\mathcal S_X$ are homeomorphic
as topological solenoids. Under \cite[Theorem~1.1]{P} they are
inequivalent as smooth solenoidal manifolds. If $H=0$, every leaf of
$\mathcal S_Y$ is diffeomorphic to the large exotic $\R^4$ of
Corollary~\ref{cor:periodic}, and every leaf of $\mathcal S_X$ is
diffeomorphic to standard $\R^4$.
\end{theorem}
\begin{proof}
Choose compatible base points in the two towers. The homeomorphism $h$
has a unique based lift $h_j:Y_j\to X_j$ at each level. Each is a
homeomorphism by lifting $h^{-1}$, and uniqueness makes them commute
with the bonding maps. Coordinate by coordinate they give the desired
homeomorphism of inverse limits.

For the differentiable assertion let $Z$ denote either base and
$\widetilde Z$ its smooth universal cover. Write $\iota:G\to K_L$ for
the map $g\mapsto(g+L_j)_j$. The solenoid is the suspension
\[
 (\widetilde Z\times K_L)/G,\qquad
 g\cdot(u,t)=(g u,t-\iota(g)).
\]
Indeed, at level $j$ a representative $(u,t)$ gives the $L_j$-class of
$g_j u$, where $g_j$ represents $t_j\in G/L_j$. These classes are
compatible and invariant under the displayed action. The resulting map
is a homeomorphism, as one sees in the charts $U\times K_L$.

The image of $\widetilde Z\times\{t\}$ is a whole leaf. In a chart
every path has constant transverse coordinate, and paths can be
continued through adjacent plaques by lifting their projection to $Z$.
Two points $(u,t)$ and $(u',t)$ in the same slice have the same image
exactly when $u'=g u$ with $g\in\ker\iota=H$. Thus, in its leaf
topology, each leaf is diffeomorphic to $\widetilde Z/H$. Every leaf is
dense because $\iota(G)$ projects onto every $G/L_j$ and is dense in
$K_L$.

For $X_0$ the leaf is $\R^4/H$, and for $Y_0$ it is $R/H$, where
$R=\widetilde{T^4\#M}$. Even when $H\ne0$, a diffeomorphism between
one leaf on each side would lift to a diffeomorphism of their smooth
universal covers $R$ and $\R^4$. The former contains $C$ and the
latter cannot contain $C$. This proves the assertion for an arbitrary
solenoidal diffeomorphism, regardless of its action on the transverse
Cantor set.
\end{proof}

\subsection*{Three choices of tower}
For a prime $p$, take $L_j=p^j\mathbb Z^4$. Here
$[G:L_j]=p^{4j}$, $H=0$, and $K_L=\mathbb Z_p^4$, where
$\mathbb Z_p=\varprojlim_j\mathbb Z/p^j\mathbb Z$.
In coordinates identifying each standard level with $T^4$, each
bonding map is multiplication by $p$. If
$\Sigma_p=\varprojlim(S^1\xleftarrow{z\mapsto z^p}S^1\leftarrow\cdots)$,
then $\mathcal S_X=\Sigma_p^4$. The theorem gives two smooth structures
on this same topological solenoid. For the second structure, each leaf
contains a locally finite family of copies of $C$, and no neighbourhood
of infinity in that leaf embeds smoothly in $S^4$.

For the full tower take $L_j=(j+1)!\mathbb Z^4$, $j\ge0$.
If $L$ has index $d$, then $d\mathbb Z^4\subset L$, so this tower is
cofinal among all finite covers. It gives the algebraic universal
covering in the terminology of \cite{Verjovsky}. Its fiber is
$\widehat{\mathbb Z}^{\,4}$, and here too the leaves distinguish two
smooth structures.

A different example is $L_j=p^j\mathbb Z\times\mathbb Z^3$. The
standard inverse limit is $\Sigma_p\times T^3$, with leaves
$\R\times T^3$. Here $H=\{0\}\times\mathbb Z^3$. The exotic tower has
leaves homeomorphic to $\R\times T^3$ with exotic universal cover.
This example explains the role of $H$ in the theorem.

\begin{corollary}
The lifted smooth structure on $\mathcal S_Y$ admits no leafwise smooth
locally free action of $\R^4$ whose orbits are the leaves and whose orbit
maps have rank four. The standard solenoid $\mathcal S_X$ admits such
an action.
\end{corollary}
\begin{proof}
On the standard suspension, translate the first factor $\R^4$; this
commutes with $G$ and descends. Its stabilizer is $H$. Conversely, a
rank-four orbit map onto a leaf is a local diffeomorphism into that leaf.
Factoring out its discrete stabilizer $D$ identifies the leaf
diffeomorphically with $\R^4/D$. Its smooth universal cover would then
be standard $\R^4$, contradicting Theorem~\ref{thm:solenoid} and its
description of the leaves.
\end{proof}

\section{Schoenflies and annulus statements}

Here the ambient smooth structure matters. The sphere $\partial C$
is smoothly embedded in $M$. Its complement has a standard ball on one
side and an exotic ball on the other. In the ordinary $S^4$, such a
configuration is impossible by the disk theorem.

\subsection*{The classical statements}
The \emph{smooth Schoenflies conjecture} in dimension four says that every
smoothly embedded $S^3\subset S^4$ bounds smooth balls on both sides. The
\emph{smooth annulus conjecture} says that the region between two disjoint
smoothly embedded $3$-spheres in $S^4$ is diffeomorphic to $S^3\times[0,1]$.
For locally flat embeddings the topological versions hold: the
Schoenflies theorem is due to Mazur and Brown \cite{Brown}, and the annulus
theorem to Kirby \cite{Ki} in dimensions $n\ge5$ and Quinn in dimension four.

\begin{lemma}\label{lem:SA}
In $S^4$, the smooth Schoenflies conjecture and the smooth annulus conjecture
are equivalent.
\end{lemma}

\begin{proof}
Assume Schoenflies. The outer sphere bounds a standard ball $D$ containing
the inner sphere, which bounds a standard ball $D'\subset\operatorname{int}D$.
By the disk theorem, $D'$ is isotopic in $\operatorname{int} D$ to a small round
ball, so $D\setminus\operatorname{int}D'\cong S^3\times[0,1]$. Conversely, assume
the annulus conjecture and let $\Sigma\subset S^4$ be a smooth $3$-sphere.
Choose a small round sphere inside one side of $\Sigma$. The region between the
two spheres is $S^3\times[0,1]$, so that side is a collar on a round ball,
hence diffeomorphic to $D^4$. Apply the argument on each side.
\end{proof}

\begin{remark}[Why the examples do not settle the classical conjectures]
If an exotic ball $A$ embeds in $S^4$, then capping $A$ by a standard
four-ball gives an exotic sphere: if the capped sphere were standard, the
disk theorem applied to the cap would make its complement standard too.
The balls from Hypothesis~\ref{thm:input}(2) cannot occur as such a region.
Thus the examples in \cite{P} leave the classical smooth Schoenflies
question open, as well as its equivalent annulus formulation.
\end{remark}

\subsection*{The complement of two balls}

\begin{corollary}[Failure in exotic ambient manifolds]\label{cor:SAexotic}
Let $B'\subset\operatorname{int}C$ be a small coordinate ball, and let $N$ be
$M$, the exotic $\R^4$ $M\setminus\{p\}$, or the periodic exotic $\R^4$ of
Corollary~\ref{cor:periodic}. Then:
\begin{enumerate}
\item \emph{(Schoenflies fails in $N$.)} The smooth $3$-sphere $\partial B$
  bounds the exotic ball $C$ in $N$.
\item \emph{(Annulus fails in $N$.)} The disjoint smooth $3$-spheres
  $\partial B$ and $\partial B'$ cobound in $N$ the region
  $H=C\setminus\operatorname{int}B'$, which is homeomorphic but not
  diffeomorphic to $S^3\times[0,1]$ (Corollary~\ref{cor:h4}).
\end{enumerate}
\end{corollary}

\begin{proof}
In each case $C$ sits in $N$ with boundary $\partial B$; in the periodic case
take any lift of $C$. The rest is Proposition~\ref{prop:disk} and
Corollary~\ref{cor:h4}.
\end{proof}

\begin{corollary}\label{cor:dichotomy}
The cobordism $H=M\setminus(\operatorname{int}B\cup\operatorname{int}B')$
admits no smooth embedding in standard $S^4$.
\end{corollary}
\begin{proof}
Suppose there were such an embedding. Its boundary consists of two
disjoint locally flat spheres. The interior of $H$ is the complementary
region between them: it is both open and closed in the complement of the
two spheres and is incident to both. Denote the two closed outer regions
by $A_1,A_2$. By topological Schoenflies both are homeomorphic to $D^4$.
Cap each by a standard smooth ball to obtain oriented smooth homotopy
spheres $Y_1,Y_2$, choosing orientations compatible with the embedded
decomposition. Replacing the two deleted balls of $M$ by $A_1,A_2$
recovers the ambient sphere. In other words
\[
 S^4\cong M\#Y_1\#Y_2=X_i\#(S\#Y_1\#Y_2).
\]
The boundary identifications give legitimate connected sums by Cerf's
theorem. This contradicts \cite[Theorem~1.1(2)]{P}. The argument is the
two-boundary version of the proof of part~(3) on page~7 of \cite{P}.
\end{proof}

\begin{corollary}[Dimension five: hypersurfaces homeomorphic to $S^4$]\label{cor:S5}
Using $M\times\R\cong\R^5\setminus\{0\}$ (Corollary~\ref{cor:stab}), view
$\Sigma = M\times\{0\}$ as a smooth hypersurface in $\R^5\subset S^5$. Then:
\begin{enumerate}
\item \emph{(Schoenflies.)} $\Sigma$ is homeomorphic to $S^4$ and bounds
  topological five-balls on both sides, but neither side is diffeomorphic to
  $D^5$. Both are exotic five-disks.
\item \emph{(Annulus.)} If $S\subset\R^5$ is a large round $4$-sphere enclosing
  $\Sigma$, then the region between $\Sigma$ and $S$ is homeomorphic to
  $S^4\times[0,1]$, by Kirby's annulus theorem, but not diffeomorphic to it.
\end{enumerate}
\end{corollary}

\begin{proof}
Each side is a compact contractible smooth five-manifold with boundary
$\Sigma$, homeomorphic to $D^5$ by the topological Schoenflies theorem. A
diffeomorphism with $D^5$ would give $M\cong S^4$. For the annulus statement,
the two ends of the region, $\Sigma\cong M$ and $S\cong S^4$, are not
diffeomorphic.
\end{proof}

\begin{remark}[Contrast with other dimensions, and with standard $S^4$]
For $n\ge5$, a homotopy $n$-sphere $\Sigma$ that embeds smoothly in
$S^{n+1}$ is standard. Indeed, $\Sigma$ bounds a compact contractible
$(n+1)$-manifold, and removing a ball gives an $h$-cobordism of dimension
$n+1\ge6$ between $S^n$ and $\Sigma$, which is a product. So exotic spheres
never embed in codimension one in those dimensions. Corollary~\ref{cor:S5}
shows that this fails for $n=4$.

For comparison, consider a smoothly embedded standard $S^4$ in $S^5$. If $\Delta$ is a side of a smooth standard $S^4\subset S^5$, then
$\Delta\cup D^5$ is a homotopy $5$-sphere. Since $\Theta_5=0$ and the
$h$-cobordism theorem holds in dimension six, it is diffeomorphic to $S^5$, so
$\Delta\cong D^5$ by the disk theorem. The annulus statement then follows as
in Lemma~\ref{lem:SA}.
\end{remark}

\section{Herman Gluck's surgery on a two-sphere}

Let $K\subset S^4$ be a smoothly embedded oriented $S^2$. Its oriented
normal two-plane bundle has Euler number $K\cdot K=0$, since
$H_2(S^4)=0$. Choose a tubular neighbourhood $N=S^2\times D^2$ and
write $E_K=S^4\setminus\operatorname{int}N$. In Gluck's construction
\cite{Gluck}, one removes $N$ and changes the attaching map on
$\partial N=S^2\times S^1$ by
\[
 \tau(x,e^{i\theta})=(R_\theta x,e^{i\theta}),
\]
where $R_\theta\in SO(3)$ is rotation about a fixed axis through angle
$\theta$. A full turn represents the nonzero element of
$\pi_1 SO(3)=\mathbb Z/2$. Denote the result by $\Sigma(K)$.

\begin{proposition}
For the unknotted two-sphere $U\subset S^4$,
$\Sigma(U)$ is diffeomorphic to the standard $S^4$.
\end{proposition}
\begin{proof}
Round the corners of $D^3\times D^2$. Its boundary is $S^4$, decomposed as
$(S^2\times D^2)\cup (D^3\times S^1)$, and $U=S^2\times\{0\}$.
On the common boundary the Gluck map extends across the exterior by
\[
 (v,e^{i\theta})\longmapsto (R_\theta v,e^{i\theta}),\qquad v\in D^3.
\]
This extension and the identity on the tubular neighbourhood identify
the reglued sphere with the original one (use the inverse extension for
the opposite gluing convention).
\end{proof}

For an arbitrary $K$, the twist still gives a homotopy sphere.
Van Kampen presents its fundamental group as $\pi_1 E_K$ modulo the
normal closure of the meridian, since $N$ is simply connected. The
twist fixes a meridian through a pole of the rotation. The original
gluing gives the same quotient, namely $\pi_1S^4=1$. Additivity of
Euler characteristic gives $\chi(\Sigma(K))=2$. Poincar\'e duality
and the universal coefficient theorem then give $H_2=H_3=0$ (in
particular $H_2$ is torsion-free). Hurewicz and Whitehead give a
homotopy equivalence with $S^4$, and Freedman's theorem gives a
homeomorphism. Whether a Gluck twist on a smoothly knotted $S^2$ in
standard $S^4$ can be exotic is a separate question. The construction
of $X_i$ in \cite{P} gives no such presentation.

There is a restriction on possible presentations. If
$\Sigma(K)\#\overline{\Sigma(K)}\cong S^4$, then $\Sigma(K)$ cannot
be one of the oriented spheres $M=X_i\#S$: take
$\overline{\Sigma(K)}$ as a further summand in Hypothesis~\ref{thm:input}.
Equivalently, a standard double of the punctured Gluck sphere already
gives an embedding of its puncture in $S^4$. For examples of standard
doubles in Gluck surgery see Gabai, Naylor and Schwartz \cite{GNS}.

A different operation is to perform the twist after taking a connected
sum with $M$. Choose the summing ball in the exterior of $K$. The two
surgeries have disjoint supports, so twisting the inherited sphere in
$S^4\#M$ gives $\Sigma(K)\#M$. By \cite[Theorem~1.1(2)]{P} this
is exotic for every $K$. For $U$ it is just $M$: the exotic structure
was already present in the ambient manifold.

\section{Cappell--Shaneson spheres}
\subsection*{The construction}
In the construction of Cappell and Shaneson \cite{CS}, let $A\in SL(3,\mathbb{Z})$ satisfy $\det(A-I)=\pm1$ (Gompf normalizes this to
$\det(A-I)=1$). The linear map $A$ descends to a diffeomorphism of
$T^3=\R^3/\mathbb{Z}^3$ fixing $0$. Let
\[
T_A = T^3\times[0,1]\,/\,(x,1)\sim(Ax,0)
\]
be its mapping torus, and let $\sigma=\{0\}\times[0,1]/\!\sim$ be the section
circle. On $H_1(T^3)$ the monodromy is $A$, and on $H_2(T^3)$
it is conjugate over $\mathbb Z$ to $A^{-T}$ by oriented duality.
Both $A-I$ and $A^{-T}-I$ are unimodular. The Wang sequence gives
the homology of $S^1\times S^3$ for $T_A$. Setting the section generator
equal to one in $\pi_1(T_A)=\mathbb Z^3\rtimes_A\mathbb Z$ leaves
$\mathbb Z^3/(A-I)\mathbb Z^3=0$. Removing the section does not change
$\pi_1$ by general position in codimension three. Surgery on it (remove
$S^1\times D^3$, glue in $D^2\times S^2$) therefore gives a simply
connected closed oriented manifold of Euler characteristic two, hence
a homotopy four-sphere $\Sigma_A^\varepsilon$. Here
$\varepsilon\in\pi_1(SO(3))=\mathbb Z/2$ records the choice relative
to a fixed normal framing. The belt sphere
$K=\{0\}\times S^2$ is a $2$-knot in $\Sigma_A^\varepsilon$ whose exterior
\[
E_A=\Sigma_A^\varepsilon\setminus\operatorname{int}\nu K \cong T_A\setminus\operatorname{int}\nu\sigma
\]
fibers over $S^1$ with fiber the punctured torus $T^3_0=T^3\setminus\operatorname{int}D^3$
and monodromy (an isotopic modification of) $A$. Conversely, as Gompf observes,
the Cappell--Shaneson spheres are precisely the homotopy four-spheres that
admit $2$-knots fibered by punctured $3$-tori, with monodromy given by the
associated matrix.

\subsection*{Status}
The Cappell--Shaneson spheres have long been the most studied potential
counterexamples to the smooth four-dimensional Poincar\'e conjecture. Akbulut
and Kirby \cite{AK} showed that the simplest example with untwisted framing is standard. Gompf \cite{G91} showed
the same for its twisted-framing companion and later, by a simpler method, for
a larger family; Akbulut showed that the infinite family $\Sigma_m$ is
standard; Kim and Yamada \cite{KY} confirmed Gompf's conjecture for traces between
$-64$ and $69$; and Iwaki \cite{I} found further infinite standard families. To our
knowledge, no Cappell--Shaneson sphere is known to be exotic, and \cite{P}
makes no claim about them; it cites the work of Akbulut and Gompf
\cite{A,G10} recognizing families of them as standard.

\subsection*{Changing the exterior by a connected sum}

\begin{corollary}\label{cor:CSsum}
For every Cappell--Shaneson sphere $\Sigma_A^\varepsilon$ and every $X_i$, the
manifold $N=X_i\#\Sigma_A^\varepsilon$ is an exotic $S^4$, whether or not
$\Sigma_A^\varepsilon$ is standard. The belt sphere $K$ survives as a
smoothly embedded two-sphere in $N$, and its exterior there is
\[
E'_A = E_A\#X_i,
\]
which is homeomorphic to $E_A$.
\end{corollary}

\begin{proof}
Hypothesis~\ref{thm:input}(1) with $S=\Sigma_A^\varepsilon$ shows that $N$ is
exotic. Perform the connected sum in a ball disjoint from a closed tubular
neighbourhood of $K$. The topological replacement of a ball described above
identifies $E_A\#X_i$ with $E_A$ relative to the boundary.
\end{proof}

This boundary-preserving homeomorphism transports the original topological bundle to $E'_A$.
The smooth situation is different.
\begin{corollary}[An obstruction to fibering over the circle]\label{cor:nofiber}
A compact connected smooth four-manifold $Q$ containing a smooth copy of
$C$ admits no smooth fiber bundle projection to $S^1$. In particular:
\begin{enumerate}
\item $E'_A$ is an exotic copy of $E_A$ and admits no smooth fibration
over $S^1$.
\item A smoothly embedded $2$-sphere in $X_i\#S$ whose exterior fibers
smoothly over $S^1$ meets every embedded copy of $C$.
\item The exotic four-torus $T^4\#M$ and every connected finite cover
have topological fibrations over $S^1$ with fiber $T^3$, and none admits
a smooth fiber bundle projection to $S^1$.
\end{enumerate}
\end{corollary}

\begin{proof}
Suppose $Q$ fibers smoothly over $S^1$. Pull back along $\R\to S^1$
and choose a connected component. This gives a cover $F\times\R$ of $Q$,
where $F$ is a connected compact smooth three-manifold, possibly with
boundary. Its universal cover is $\widetilde F\times\R$.

We claim that $\widetilde F$ embeds smoothly in $S^3$. Take the closed
double $D F$ if $\partial F\ne\varnothing$, and $D F=F$ otherwise.
Folding the double onto one copy gives a retraction; thus the inclusion
$F\subset D F$ is injective on fundamental groups. A component over $F$
in the universal cover of $D F$ is consequently its universal cover.
By \cite[Theorem~1.1]{GeKo}, the universal cover of a closed connected
three-manifold is homeomorphic to $S^3$, $\R^3$, $S^2\times\R$, or
$S^3$ minus a tame Cantor set. Each is an open subset of $S^3$ up to
homeomorphism. Uniqueness of smoothing in dimension three gives a
diffeomorphism to that open subset, proving the claim.

Lift the embedding of $C$ to $\widetilde F\times\R$. Its composition with
\[
 \widetilde F\times\R\hookrightarrow S^3\times\R
       \cong S^4\setminus\{\text{two points}\}
\]
contradicts Hypothesis~\ref{thm:input}(2). For (1), $E'_A$ contains the
punctured $X_i$, whereas $E_A$ has its given smooth bundle projection.
For (2), if the knot missed a compact copy of $C$, a sufficiently small
tubular neighbourhood would miss it too. For (3), use the homeomorphisms
of the finite covers with $\R^4/L$ and any primitive homomorphism
$L\to\mathbb Z$.
\end{proof}

\begin{question}\label{q:CS}
Does some sphere of the form $X_i\#S$ admit a $2$-knot whose exterior
fibers smoothly over the circle? In the case of fiber
$T^3\setminus\operatorname{int}D^3$, Gompf's characterization \cite{G10}
asks precisely whether a Cappell--Shaneson sphere belongs to this
particular family up to oriented diffeomorphism (with a choice of
orientation on the Cappell--Shaneson sphere). An affirmative answer
would produce an exotic Cappell--Shaneson sphere.
\end{question}

\section*{Funding}
This work was supported by Proyecto PAPIIT, Direcci\'on General de Asuntos del Personal Acad\'emico, Universidad Nacional Aut\'onoma de M\'exico [grant number IN103324].
\section*{Acknowledgments}
Claude (Anthropic) assisted with the first draft. ChatGPT (OpenAI)
assisted with the mathematical review and with the sections on Gluck
surgery, connected sums, covering spaces and solenoids. The author is responsible
for the text.

\medskip
\noindent\textbf{Alberto Verjovsky}\\
Instituto de Matem\'aticas, Unidad Cuernavaca, Universidad Nacional Aut\'onoma de M\'exico.\\
Av. Universidad s/n, Col. Lomas de Chamilpa, C.P. 62210, Cuernavaca, Morelos, M\'exico.\\
\href{mailto:albertoverjovsky@gmail.com}{\nolinkurl{albertoverjovsky@gmail.com}}

\end{document}